\documentclass{rendiconti}

\usepackage{lipsum} % solo per il testo dimostrativo: eliminare nell'articolo vero
\usepackage{amssymb}

\journaldata{Vol. 84}{2026}{1--20}{}
\journalLogo{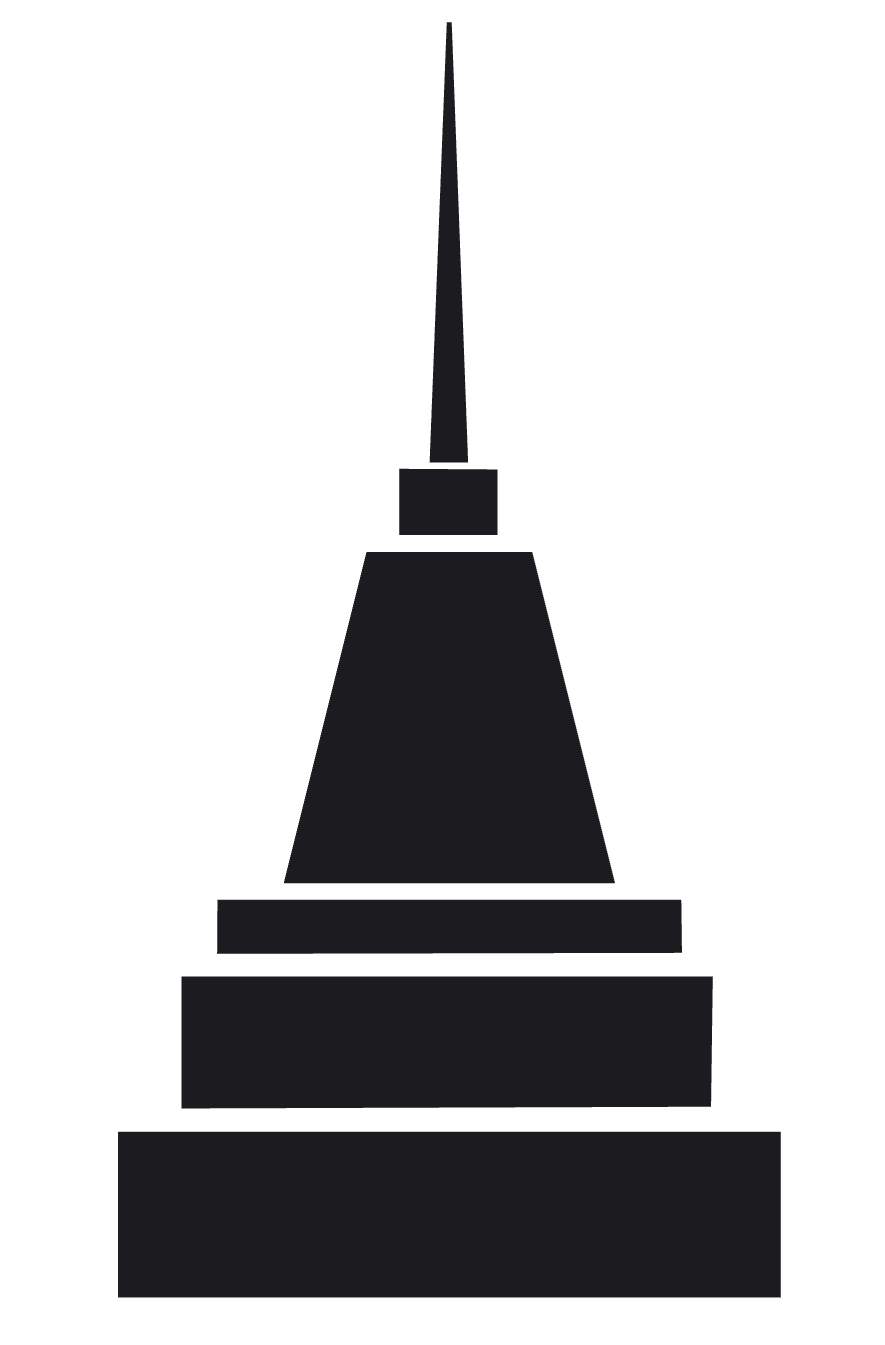} % PDF, PNG o JPG; se manca appare il monogramma RT
\journalLogoDrop{13.mm} % abbassamento: allinea la base del logo alla riga del DOI
\shorttitle{Theory and Applications of  $({p},{q})$-Quasi-Monomials}
\shortauthors{M. Fadel and C. Cesarano}
\dates{19 August  2026}{8 December 2026}

\communicatedby{}



\title{Theory and Applications of  $({p},{q})$-Quasi-Monomials}

\newcommand{\autoreA}{\RendicontiAuthor{Mohammed Fadel   }{Department of Mathematics, University of Lahej, Lahej 73560, Yemen}{mohdfadel80@gmail.com}}
\newcommand{\autoreB}{\RendicontiAuthor{Clemente Cesarano}{Section of Mathematics, International Telematic University Uninettuno, Corso Vittorio Emanuele II,
		39, 00186 Roma}{c.cesarano@uninettuno.it}}

\begin{document}
\author{\autoreA\autoreB}
\maketitle

\begin{abstract}
The main purpose of this paper is to   extend   the concept of the $(p,q)$-monomiality principle for $(p,q)$-polynomials and explore its associated formalism.  We define the $(p,q)$-quasi-monomiality and exploit it  to find the
$({p,q})$-monomiality properties of  the $({p,q})$-Appell polynomials. Also, this extension is applied to establish the $(p,q)$-monomiality features for the 2-variable $({p,q})$-Hermite polynomials  and $({p,q})$-Gould-Hopper polynomials and then  develop  their related formalism.
\end{abstract}

\articleinfo

\section{Introduction} 
The idea of $(p,q)$-calculus was developed throughout the late $20^{th}$ century. 		The $(p,q)$-calculus is an extension of the $q$-calculus; for $p=1$, the $(p,q)$-calculus is equivalent to the $q$-calculus. The $(p,q)$-calculus drew interest from academics in mathematics, physics and engineering. Several mathematicians and physicists have created $(p,q)$-calculus ideas due to their deep engagement in these problems.	  
The $(p,q)$-calculus has been popular in a variety of domains, spanning calculus, differential equations, quantum theory, number theory and approximation theory. The $(p,q)$-analogues of certain special polynomials, families of $(p,q)$-hybrid polynomials,    as well as $(p,q)$-linear operators   have been developed and researched \cite{sadjang2018fundamental,MR1116019,sadjang2017p,sadjang2015p,Razaon2021,Corcino,khanwaseem,Fadel26M,Srivastava,Acar16, acar2018approximation7,Ilarslan18,mohiuddine2018durrmeyer,	achour9operators,Dieudonneu249,Motreanu249}.	\\

\noindent
We quickly go over a few notations and terminology related to $(p,q)$-calculus.\\

\noindent	The $(p,q)$-number was provided as \cite{MR1116019}: 
\begin{equation} \label{3eq1.1}
	[\omega]_{p,q}= \frac {p^\omega-q^\omega} {p-q},\qquad 0<q<p\leq1,\omega\in\mathbb{N}.
\end{equation}

\noindent	The $(p,q)$-factorial was outlined as \cite {MR1116019}:
\begin{equation*}
	{[\omega]_{p,q}{!}}=\prod_{k=1}^{\omega}[k]_{p,q},\quad\qquad \omega\geq1.
\end{equation*}

\noindent
The respective two $({p,q})$-exponential functions $e_{p,q}(x)$ and $E_{p,q}(x)$ were expressed as \cite{MR1116019}:
\begin{equation}\label{3eq9.1}
	e_{p,q} (x)  = \sum_{\omega=0}^{\infty} p^{\left(_ {2}^{\omega} \right)}\frac{x^{\omega}}{[\omega]_{p,q}{!}}
\end{equation}
and
\begin{equation}\label{3eq10.1}
	E_{p,q} (x)  = \sum_{\omega=0}^{\infty} ~ q^{\left(_ {2}^{\omega} \right)}\frac{x^\omega}{[\omega]_{p,q}{!}}.
\end{equation}
\\

\noindent
The  $({p,q})$-derivative  for  a $(p,q)$-function $f$ regard  to $x$  was stated as \cite{burban1994p,sadjang2018fundamental}:

\begin{equation} \label{3eq18.1}
	D_{p,q,x} f(x)= \frac{f(px)-f(qx)}{(p-q)x}, \qquad\quad x\neq 0,
\end{equation}
which yields   the next rules:
%	\begin{equation}\label{3eq19.1}
	%		D_{p,q,x} \Big(af(x)+bg(x)\Big)= aD_{p,q,x}f(x)+bD_{p,q,x}g(x)
	%	\end{equation}
%	and
%	\begin{equation}\label{3eq20.1oo}
	%		D_{p,q,x} \big(fg(x)\big) =f(px) D_{p,q,x}g(x)+ g(qx) D_{p,q,x} (f(x)),
	%	\end{equation}
%	or, equivalently
\begin{equation} \label{3eq20.1}
	D _{p,q,x}\big(fg(x)\big) =g(px)D_{p,q}f(x)+ f(qx) D_{p,q}g(x),
\end{equation}
%	and
%\begin{equation}\label{1eq160.10}
%	{D}_{p,q,r} \big(f(r)/g(r)\big) =\frac{ g(qr) {D}_{p,q,r} f(r)-f(pr) {D}_{p,q,r}g(r)}{g(pr)g(qr)},
%\end{equation}
%respectively.\\ 

\noindent
%The $({p,q})$-derivative satisfied the following quotient rules\cite{sadjang2018fundamental}
%
%\begin{equation*} 
%	D_{p,q,x} \bigg(\frac{f}{g}\bigg)(x)= \frac{g(qx)D_{p,q,x}f(x)-f(qx)D_{p,q,x}g(x)}{g(px)g(qx)},
%\end{equation*}
%or, equivalently
%\begin{equation*} 
%	D_{p,q,x} \bigg(\frac{f}{g}\bigg)(x)= \frac{g(px)D_{p,q,x}f(x)-f(px)D_{p,q,x}g(x)}{g(px)g(qx)}.
%\end{equation*}
\begin{equation}\label{3eq21.1}
	D_{p,q,x}~x^\omega=[\omega]_{p,q}x^{\omega-1},
\end{equation}

\begin{equation}\label{3eq22.1}
	D_{p,q,x}~e_{p,q} (\alpha x )=\alpha  e_{p,q} {(\alpha px)}\\
\end{equation}
and
\begin{equation}\label{188}
	D^\omega_{p,q,x}~e_{p,q} (\alpha x)=\alpha^\omega e_{p,q} (\alpha px).
\end{equation} 
The $(p,q)$-derivative of $e_{p,q} (yt^2 )$  was defined as follows  \cite{Razaon2021}:
\begin{equation}\label{1eq14.2}
	{D}_{p,q,t}~e_{p,q} (yt^2 )=pyte_{p,q} (p^2yt^2)+qyt~ e_{p,q} (pqyt^2).
\end{equation}

%	Recently, many researchers introduced and studied some hybrid special polynomials related to $q$-Appell polynomials $\{\mathcal{A}_{n,q}(x)\}_{n=0}^\infty$ and $(p,q)$-Appell polynomials $\{\mathcal{A}_{n,p,q}(x)\}_{n=0}^\infty$ \cite{yasmin2019certain,yasmin2019pqhy}.\\
%
%\noindent
%The polynomial sequence  $\{\mathcal{A}_{n,p,q}(x)\}_{n=0}^\infty$ (of degree $n$) are called $(p,q)$-Appell polynomials provided that they satisfy the $(p,q)$-differential equation given by:
%
%\begin{equation}\label{5eq12.1}
%	D_{p,q,x}\{\mathcal{A}_{n,p,q}(x)\}=[n]_{p,q}
%	\mathcal{A}_{n-1,p,q}(px) ,\qquad n=0,1,2,3,\dots,~~ p,q\in\mathbb{C}, ~~0<q<p\leq1.
%\end{equation}
\noindent The subsequent generating function was used to specify the $(p,q)$-Appell polynomials  $\mathcal{A}_{\omega,p,q}(x)$ \cite{sadjang2017p}:
\begin{equation}\label{5eq13.1}
	\mathcal{A}_{p,q}(t)~e_{p,q}(xt)
	=\sum_{\omega=0}^{\infty}\mathcal{A}_{\omega,p,q}(x) \frac{t^\omega}  {[\omega]_{p,q}{!}},\qquad \mathcal{A}_{p,q}(t)\ne0,~~ \mathcal{A}_{0,p,q}=1,
\end{equation}

%\begin{equation}\label{5eq14.1}
%	\mathcal{A}_{n,p,q}:=\mathcal{A}_{p,q}(0)
%\end{equation}

where
 \begin{equation}\label{5eq15.1}
			\mathcal{A}_{p,q}(t)~
			=\sum_{\omega=0}^{\infty}\mathcal{A}_{\omega,p,q} \frac{t^\omega}  {[\omega]_{p,q}{!}}
		\end{equation}

and   $	\mathcal{A}_{\omega,p,q}:=\mathcal{A}_{\omega,p,q}(0)$ denoted the $(p,q)$-Appell numbers. \\

\noindent
The $(p,q)$ and $q$-Hermite polynomials are used in quantum mechanics and the investigation of classical boundary-value issues in parabolic regions using parabolic coordinates.
The $(p,q)$-Hermite polynomials were originally formulated and several known formulas were explored by Duran {\em et al.} \cite{duran2017note}. Moreover, Raza {\em et al.}   \cite{Razaon2021} and Fadel {\em et al.}   \cite{Fadelvariableu} generated certain properties of the   2 and 3-variable $(p,q)$-Hermite polynomials respectively. \\

\noindent Based on \cite{Razaon2021}, the generating function of the two-variable $(p,q)$-Hermite polynomials (2V$(p,q)$HP) $H_{\omega,p,q}(x,y)$ was expressed as outlined below:
\begin{equation}\label{1eq1.2}
	e_{p,q} (xt)~ e_{p,q} (yt^2)=\sum_{\omega=0}^{\infty}H_{\omega,p,q}(x,y) \frac{t^{\omega}}  {[\omega]_{p,q}{!}}.
\end{equation}
%and series definition 
%\begin{equation}\label{1eq3.2}
%	H_{n,p,q}(x,y)=[n]_{p,q}!\sum_{k=0} ^{\lbrack {n/}{2}\rbrack}\frac{(x)^{n-2k}_{p,q} (y)^{k}_{p,q}}{[n-2k]_{p,q}![k]_{p,q}!}.
%\end{equation}

%	The classical Hermite polynomials $H_{n}(x)$ are defined by means of the following  generating function  \cite{MR1254207}:
%	\begin{equation}\label{3eq24.1}
	%		e^{2xt-t^{2}}=\sum_{n=0}^{\infty}H_{n}(x)\frac{t^n}{n{!}}~~
	%	\end{equation}
%	and its series definition \cite{MR1254207}
%	\begin{equation}\label{3eq25.1}
	%		H_{n}(x)=\sum_{k=0}^{\lbrack {n/}{2}\rbrack}\frac{(-1)^k n! }{k!(n-2k)!}(2x)^{n-2k}.
	%	\end{equation}

%
%\begin{equation}\label{1eq16.2}
%	D_{p,q,t}~e_{p,q} (yt^2 )=pyt~ e_{p,q} (p^2yt^2)+qyt~ e_{p,q} (pqyt^2) .
%\end{equation}

\noindent
The idea of the monomiality principle is helpful when researching the characteristics of particular special polynomials.  It helps to  understand certain special polynomials by establishing two operators that convert them into $\omega^{th}$ degree multiplicative operators on a constant, often 1. This concept  dates back to the early 1900s, when J. F. Steffensen \cite{steffensen1941poweroid} suggested the meaning of poweroid. Dattoli \cite{dattoli1999hermite} later formulated and refined it. Dattoli and co-authors \cite{dattoli1997quasi} explored quasi-monomials for differential and finite difference operators and demonstrated how they may be used to generate and construct isospectral problem classes.
Dattoli \cite{ dattoli1999hermite} refined and expanded the idea of quasi-monomiality.  Y. B. Cheikh \cite{cheikh2003some} demonstrated that some families of special polynomials can be expressed as "quasi-monomials" by establishing the derivative and multiplicative operators appropriately. Ricci and Tavkhelidze \cite{RicT} provided a useful summary of operational methods for certain special polynomials.	
Recently,	Raza {\em et al.} \cite{RazaMonomiality26} extensively expanded the concept of monomiality principle for  $q$-polynomials. This idea is a very useful tool for investigating the quasi-monomiality of some $q$-special polynomials. Through employing the monomiality principle for $q$-polynomials, multiple researchers have lately built and examined hybrid families of $q$-polynomials \cite{Wani26,raza2025monomiality,fadelHopper,cao2024Laguerre, RazaMonomiality26,Razaon202399,Fadel26Fadel}. \\

\vspace{0.4cm}

\noindent
This work advances the concept of $(p,q)$-monomiality and its formalism, motivated by the use of $(p,q)$-special functions in multiple domains of science and mathematics. Its practical applications include generating novel families of $(p,q)$-polynomials and figuring out the attributes of existing ones. This work defines the concept of $(p,q)$-quasi-monomiality and employs it to investigate the features  of $({p,q})$-monomiality properties for the  $(p,q)$-Appell polynomials.  Moreover, this concept is also used to broaden the associated formalism and explore the $(p,q)$-monomiality features of the 2-variable $({p,q})$-Hermite polynomials and $({p,q})$-Gould-Hopper polynomials.\\

\noindent
At the subsequent section, we construct the $(p,q)$-quasi monomiality characteristics and employ them to investigate these features for the $(p,q)$-Appell polynomials.

\section{Concept of $(p,q)$-monomiality principle}
To create the idea  of the  $(p,q)$-monomiality principle for $(p,q)$-polynomials, we expand on the $q$-monomiality principle. In this part, we introduce the idea of $(p,q)$-quasi-monomiality features and explore their features. We also exploit these properties to  discuss the $(p,q)$-monomiality connection for the $(p,q)$-Appell polynomials.\\

%
%It has been realized that the use of monomility principle have simplified special polynomials.
%In this section, we introduce the definition of $(p,q)$-quasi monomials  and exploit its to define the relation of 2V$pq$HP .\\
\noindent
To investigate the $(p,q)$-monomiality properties, we define the $(p,q)$-dilatation operators $T^s_{p,x}, T^s_{q,x}$ and $T^s_{p,q,x}$ below:
\begin{definition}
	The $(p,q)$-dilatation operators $T^s_{p,x}, T^s_{q,x}$ and $T^s_{p,q,x}$ act  on any function of the complex variable $x$ respectively as follows:
	\begin{equation}\label{1eq26.o2}
		T^s_{p,x} f_{(p,q)}(x)=f_{(p,q)}(p^sx), \qquad\qquad	T^s_{q,x} f_{(p,q)}(x)=f_{(p,q)}(q^sx), \qquad s\in \mathbb{R}
	\end{equation}
	%	\begin{equation}\label{1eqi26.2}
		%		T^s_{q,x} f_{(p,q)}(x)=f_{(p,q)}(q^sx), \qquad\qquad \qquad s\in \mathbb{R},
		%	\end{equation}
	and
	\begin{equation}\label{1eq26.2}
		T^s_{p,q,x} f_{(p,q)}(x)=f_{(p,q)}((p^s,q^s)x), \qquad\qquad s\in \mathbb{R}
	\end{equation}
	and fulfill the subsequent stipulation:
	\begin{equation}\label{01eq302.1000}
		T_{p,x}^{-s}T^s_{p,x} f_{(p,q)}(x)=f_{(p,q)}(x).
	\end{equation}
	For $p=1$, equation \eqref{1eq26.2} yields the $q$-dilatation operator  given as \cite{florenini1993}:
		\begin{equation}\label{1eq26.o2uu}
				T_{q,x}^s f_q(x)=f_q(q^sx), \qquad \qquad\qquad\qquad\qquad s\in \mathbb{R}.
			\end{equation}
			In view of equation \eqref{1eq26.o2uu}, it is clear we can write $T^s_{q,x}=T^s_{x}$.
\end{definition}

\begin{definition}

	\noindent
	For the set of $(p,q)$-polynomials $p_{\omega,p,q}(x)~~ (\omega\in\mathbb{N}, x\in\mathbb{C})$, we define two $(p,q)$-operators ${\hat{M}_{p,q}}$ and ${\hat{P}_{p,q}}$, which are referred to  $(p,q)$-multiplicative and $(p,q)$-derivative operators, correspondingly:
	
	%\begin{equation*}
	%	p^{-1}{\hat{M}_{p,q}}~\{p_{n,p,q}(x)\}=p_{n+1,p,q}(\frac{x}{p}),
	%\end{equation*} 
	%or, equivalently
	\begin{equation}\label{3eq1.5}
		{\hat{M}_{p,q}}~\{p_{\omega,p,q}(x)\}=p~p_{n+1,p,q}(\frac{x}{p})=pT^{-1}_{p,x}~p_{\omega+1,p,q}(x)
	\end{equation}
	and 
	\begin{equation}\label{3eq2.5}
		{\hat{P}_{p,q}}\{p_{\omega,p,q}(x)\}=[\omega]_{p,q}p_{\omega-1,p,q}(px)=T_{p,x}[\omega]_{p,q} p_{\omega-1,p,q}(x).
	\end{equation}
	The commutation relation is fulfilled as specified below by the $(p,q)$-operators ${\hat{M}_{p,q}}$ and ${\hat{P}_{p,q}}$:
	\begin{equation}\label{3eq3.5}
		[{\hat{M}_{p,q}},{\hat{P}_{p,q}}]={\hat{P}_{p,q}}{\hat{M}_{p,q}}-{\hat{M}_{p,q}}{\hat{P}_{p,q}}.
	\end{equation}
	The $(p,q)$-operators ${\hat{M}_{p,q}}$ and ${\hat{P}_{p,q}}$ have $(p,q)$-differential equations that satisfy by $p_{\omega,p,q}(x)$:
	\begin{equation}\label{3eq4.5}
		{\hat{M}_{p,q}}
		{\hat{P}_{p,q}}~\{p_{\omega,p,q}(x)\}=[\omega]_{p,q}~p_{\omega,p,q}(x)
	\end{equation}
	and
	\begin{equation}\label{3eq5.50}
		{\hat{P}_{p,q}}
		{\hat{M}_{p,q}}~\{p_{\omega,p,q}(x)\}=[\omega+1]_{p,q}~p_{\omega,p,q}(x).
	\end{equation}\
	In view of equations \eqref{3eq3.5}, \eqref{3eq4.5} and \eqref{3eq5.50}, we have
	\begin{equation}\label{3eq6.5}
		[{\hat{P}_{p,q}},{\hat{M}_{p,q}}]={\hat{P}_{p,q}}{\hat{M}_{p,q}}-{\hat{M}_{p,q}}{\hat{P}_{p,q}}=[\omega+1]_{p,q}-[\omega]_{p,q}.
	\end{equation}
	Meanwhile, considering equation \eqref{3eq1.5}, that exist
	\begin{equation}\label{3eq7.5}
		{\hat{M}_{p,q}^r}~\{p_{\omega,p,q}(x)\}=p^{r^2}~p_{\omega+r,p,q}(\frac{x}{p^r}).
	\end{equation}
	The $(p,q)$-sequel $p_{0,p,q}(x)=1$, then $p_{\omega,p,q}(x)$ can be clearly stated in this manner:
	%\begin{equation}\label{3eq8.5}
	%	{\hat{M}_{p,q}}
	%	^r\{1\}=~p^{r^2}p_{r,p,q}(\frac{x}{p^r})=p^{r^2}T^{-r}_xp_{r,p,q}(x),
	%\end{equation}
	%or, equivalently
	\begin{equation*}
		~{\hat{M}_{p,q}}
		^r\{1\}=p_{r,p,q}(x).
	\end{equation*}
	Therefore, the generating function of $p_{\omega,p,q}(x)$ can potentially be constructed namely:
	\begin{equation}\label{3eq9.5}
		\mathbb{G}_{p,q}(x,t)(x)=e_{p,q}({\hat{M}_{p,q}}t)
		\{1\}=\sum_{\omega=0}^{\infty}~p_{\omega,p,q}(x)\frac{t^\omega}{[\omega]_{p,q}!}.
	\end{equation}
	Moreover, considering
	\begin{multline}
		\hat{P}_{p,q}e_{p,q}(\hat{M}_{p,q}t)\{1\}=\hat{P}_{p,q} \sum_{\omega=0}^{\infty}~p_{\omega,p,q}(x)\frac{t^\omega}{[\omega]_{p,q}!}\\=\sum_{\omega=1}^{\infty}\frac{t^\omega}{[\omega-1]_{p,q}!}p_{\omega-1,p,q}(px)=tT_{p,x}\sum_{\omega=0}^{\infty}\frac{t^\omega}{[\omega]_{p,q}!}p_{\omega,p,q}(x),	
	\end{multline}
	consequently, $p_{\omega,p,q}(x)$ satisfies the following identity:
	\begin{equation}
		\hat{P}_{p,q} e_{p,q}(\hat{M}_{p,q}t)=tT_{p,x} e_{p,q}(\hat{M}_{p,q}t).	
	\end{equation}
\end{definition}
\noindent
For the sake of $(p,q)$-Appell polynomials $\mathcal{A}_{\omega,p,q}(x)$, we provide its $(p,q)$-quasi-monomial.\\

%\noindent
%We note that the $(p,q)$AP $A_{\omega,p,q}(x,y)$ have the following $(p,q)$-multiplicative and $(p,q)$-derivative operators under the action of the $(p,q)$-operators:\\

%\noindent
%In order to provide some monomial context for the $(p,q)$-Appell polynomials, the following result is proved:
\begin{theorem}\label{1exist} 
	The subsequent $(p,q)$-multiplicative and $(p,q)$-derivative operators treat the $(p,q)$-Appell polynomials $\mathcal{A}_{\omega,p,q}(x)$ as $(p,q)$-quasi-monomials:
	\begin{equation}
		\hat{M}_{(p,q)A}=x\frac{\mathcal{A}_{p,q}(pT_{p,x}^{-1}	{D}_{p,q,x})}{\mathcal{A}_{p,q}(T_{p,x}^{-1}	{D}_{p,q,x})}T_{p,x}+\frac{\mathcal{A}_{p,q}^{'}(T_{p,x}^{-1}	{D}_{p,q,x})}{\mathcal{A}_{p,q}(T_{p,x}^{-1}	{D}_{p,q,x})}T_{q,x},\qquad\qquad\label{eqn:linie-0000i1} 
	\end{equation}
	\text{	or, alternatively}
	
	\begin{equation}
		\hat{M}_{(p,q)A}=x\frac{\mathcal{A}_{p,q}(qT^{-1}_{p,x}{D}_{p,q,x})}{\mathcal{A}_{p,q}(T^{-1}_{p,x}{D}_{p,q,x})}T_{p,x}+\frac{\mathcal{A}_{p,q}^{'}(T^{-1}_{p,x}{D}_{p,q,x})}{\mathcal{A}_{p,q}(T^{-1}_{p,x}{D}_{p,q,x})}T_{p,x},\qquad\qquad\label{eqn:line-000010jj} 
	\end{equation}

	and
	\begin{equation}\label{1eq011130.2}
		\hat{P}_{{(p,q)}A}=T^{-1}_{p,x}{D}_{p,q,x},
	\end{equation}
	respectively.
\end{theorem}
\begin{proof}
	\noindent
	By employing equation \eqref{3eq20.1} to take the $(p,q)$-partial derivative of each side of the equation \eqref{5eq13.1} with  regard to $t$, it can be concluded that
	\begin{equation}\label{500}
		\mathcal{A}_{p,q}(pt){D}_{p,q,t}~e_{p,q}(xt)+	{D}_{p,q,t}\mathcal{A}_{p,q}(t)e_{p,q} (qxt)=\sum_{\omega=0}^{\infty} \mathcal{A}_{\omega,p,q}(x){D}_{p,q,t}\frac{t^{\omega}}{[\omega]_{p,q}{!}}.
	\end{equation}	
	
	\noindent Using equations \eqref{3eq22.1} and \eqref{1eq26.o2} in equation  \eqref{500},  we have	
	\begin{equation}\label{2.18}
		\bigg(x\frac{\mathcal{A}_{p,q}(pt)}{\mathcal{A}_{p,q}(t)}T_{p,x}+\frac{\mathcal{A}_{p,q}^{'}(t)}{\mathcal{A}_{p,q}(t)}T_{q,x}\bigg)\mathcal{A}_{p,q}(t)~e_{p,q} (xt)=\sum_{\omega=1}^{\infty} \mathcal{A}_{\omega,p,q}(x)\frac{t^{\omega-1}}{[\omega-1]_{p,q}{!}}.
	\end{equation}
	\noindent
	Since  \cite{sadjang2017p} ${D}_{p,q,x} \mathcal{A}_{p,q}(t)~e_{p,q} (xt)=t\mathcal{A}_{p,q}(t)~e_{p,q}(pxt)$, then using equation \eqref{1eq26.o2}, we deduce 
	\begin{equation}\label{1eq1100.2}
		T_{p,x}^{-1}	{D}_{p,q,x}\mathcal{A}_{p,q}(t)~e_{p,q} (xt)=t\mathcal{A}_{p,q}(t)~e_{p,q} (xt).
	\end{equation}
	Given that $\frac{\mathcal{A}_{p,q}(pt)}{\mathcal{A}_{p,q}(t)}$ and  $\frac{\mathcal{A}_{p,q}^{'}(t)}{\mathcal{A}_{p,q}(t)}$ have $(p,q)$-power series expands in $t$ and $\mathcal{A}_{p,q}(t)$ is an invertible series of $t$, equation \eqref{2.18} provides
	\begin{multline}\label{218}
		\bigg(x\frac{\mathcal{A}_{p,q}(pT_{p,x}^{-1}	{D}_{p,q,x})}{\mathcal{A}_{p,q}(T_{p,x}^{-1}	{D}_{p,q,x})}T_{p,x}+\frac{\mathcal{A}_{p,q}^{'}(T_{p,x}^{-1}	{D}_{p,q,x})}{\mathcal{A}_{p,q}(T_{p,x}^{-1}	{D}_{p,q,x})}T_{q,x}\bigg)\mathcal{A}_{p,q}(t)~e_{p,q} (xt)\\=\sum_{\omega=0}^{\infty} \mathcal{A}_{\omega,p,q}(x)\frac{t^{\omega-1}}{[\omega-1]_{p,q}{!}},
	\end{multline} 
	%\begin{equation}
	%	\bigg(x\frac{\mathcal{A}_{(p,q)}(q\hat{D}_{p,q,x})}{\mathcal{A}_{(p,q)}(\hat{D}_{p,q,x})}T_{x,p}+\frac{\mathcal{A}_{(p,q)}^{'}(\hat{D}_{p,q,x})}{\mathcal{A}_{(p,q)}(\hat{D}_{p,q,x})}T_{x,p}\bigg)\mathcal{A}_{(p,q)}(t)~e_{(p,q)} (xt)=\sum_{n=0}^{\infty} \mathcal{A}_{n,p,q}(x)[n]_{p,q}\frac{t^{n-1}}{[n]_{p,q}{!}},
	%\end{equation} 
	%\begin{equation}\label{500}
	%	~e_{p,q}(pxt)	\mathcal{A}_{(p,q)}^{'}(t)+	xe_{p,q} (pxt)\mathcal{A}_{(p,q)}(qt)=\sum_{n=0}^{\infty} \mathcal{A}_{n,p,q}(x)\hat{D}_{p,q,t}\frac{t^{n}}{[n]_{p,q}{!}}.
	%\end{equation}	
	which in view of equation \eqref{5eq13.1}, equation \eqref{218} becomes
	\begin{multline*}
		\bigg(x\frac{\mathcal{A}_{p,q}(pT_{p,x}^{-1}	{D}_{p,q,x})}{\mathcal{A}_{p,q}(T_{p,x}^{-1}	{D}_{p,q,x})}T_{p,x}+\frac{\mathcal{A}_{p,q}^{'}(T_{p,x}^{-1}	{D}_{p,q,x})}{\mathcal{A}_{p,q}(T_{p,x}^{-1}	{D}_{p,q,x})}T_{q,x}\bigg)\sum_{\omega=0}^{\infty} \mathcal{A}_{\omega,p,q}(x)\frac{t^{\omega}}{[\omega]_{p,q}{!}}\\=\sum_{\omega=0}^{\infty} \mathcal{A}_{\omega+1,p,q}(x)\frac{t^{\omega}}{[\omega]_{p,q}{!}}.
	\end{multline*}
	At last, we have assertion \eqref{eqn:linie-0000i1} by putting the  identical powers of $t$ on the two sides of the aforementioned equation are equal.\\
	
	\noindent
	Similarly, using the fact that $\frac{\mathcal{A}_{p,q}(qt)}{\mathcal{A}_{p,q}(t)}$  and $\frac{\mathcal{A}^{'}_{p,q}(t)}{\mathcal{A}_{p,q}(t)}$ have $(p,q)$-power series expands in $t$ and applying  the $(p,q)$-partial derivative of each  part of  equation \eqref{5eq13.1}  with regard
	to $t$ through  putting  $f(t)=\mathcal{A}_{p,q}(t)$ and $g(t)=e_{p,q}(xt)$,   we arrive assertion \eqref{eqn:line-000010jj} by following the same lines of proof  equation \eqref{eqn:linie-0000i1}. \\

	\noindent
	Also, applying equation \eqref{5eq13.1} in equation \eqref{1eq1100.2} and then equating the identical powers of $t$ on each part of  the resultant equation, we gain
	\begin{equation*}
		T^{-1}_{p,x}	{D}_{p,q,x}~\mathcal{A}_{\omega,p,q}(x)=[\omega]_{p,q} ~\mathcal{A}_{\omega-1,p,q}(x).
	\end{equation*}
	From equation \eqref{3eq2.5},	above formula proves assertion \eqref{1eq011130.2}.
\end{proof}\

\noindent
We infer the subsequent outcome from Theorem \ref{1exist}:
\begin{corollary}
	For  ${(p,q)}$-Appell polynomials, the following ${(p,q)}$-differential equation holds true:
	\begin{multline}\label{eqqq8}
		\bigg(x\frac{\mathcal{A}_{p,q}(pT_{p,x}^{-1}	{D}_{p,q,x})}{\mathcal{A}_{p,q}(T_{p,x}^{-1}	{D}_{p,q,x})}{D}_{p,q,x}+\frac{\mathcal{A}_{p,q}^{'}(T_{p,x}^{-1}	{D}_{p,q,x})}{\mathcal{A}_{p,q}(T_{p,x}^{-1}	{D}_{p,q,x})}T_{q,x}T^{-1}_{p,x}{D}_{p,q,x}-[\omega]_{p,q}\bigg)\mathcal{A}_{\omega,p,q}(x)=0,
	\end{multline}
	\text{or, alternatively} 
	\begin{equation}\label{0eqqq78}
		\bigg(x\frac{\mathcal{A}_{p,q}(qT^{-1}_{p,x}{D}_{p,q,x})}{\mathcal{A}_{p,q}(T^{-1}_{p,x}{D}_{p,q,x})}{D}_{p,q,x}+\frac{\mathcal{A}_{p,q}^{'}(T^{-1}_{p,x}{D}_{p,q,x})}{\mathcal{A}_{p,q}(T^{-1}_{p,x}{D}_{p,q,x})}{D}_{p,q,x}-[\omega]_{p,q}\bigg)\mathcal{A}_{\omega,p,q}(x)=0.
	\end{equation}
\end{corollary}
\begin{proof}
	The assertion \eqref{eqqq8} is derived from the expressions \eqref{eqn:linie-0000i1} and \eqref{1eq011130.2} of the $(p,q)$-multiplicative and $(p,q)$-derivative operators in the monomiality equation \eqref{3eq4.5}.\\

	\noindent
	Similarly, applying expressions \eqref{eqn:line-000010jj} and  \eqref{1eq011130.2}  of the $(p,q)$-multiplicative and $(p,q)$-derivative operators
	in monomiality equation \eqref{3eq4.5}, assertion \eqref{0eqqq78} is proved.	
\end{proof}

\begin{remark}
	For $p=1$, equations \eqref{eqn:linie-0000i1} or \eqref{eqn:line-000010jj} and \eqref{1eq011130.2} yield the respective $q$-multiplicative and $q$-derivative operators of ${q}$-Appell polynomials $\mathcal{A}_{\omega,q}(x)$, as shown in \cite{RazaMonomiality26}:
	
	\begin{equation*}
		\hat{M}_{qAP}=x+\frac{\mathcal{A}_{q}^{'}(	{D}_{q,x})}{\mathcal{A}_{q}(	{D}_{q,x})}T_{q,x},
	\end{equation*}	
	or, alternatively 	\begin{equation*}\label{01eq00130.2oppo}
		\hat{M}_{qAP}=x\frac{\mathcal{A}_{q}(q{D}_{q,x})}{\mathcal{A}_{q}({D}_{q,x})}+\frac{\mathcal{A}_{q}^{'}({D}_{q,x})}{\mathcal{A}_{(q)}({D}_{q,x})},
	\end{equation*} 
	\begin{equation*}
		\hat{P}_{qAP}={D}_{q,x},
	\end{equation*}
	where  $T_{q,x}$ are given at equation     \eqref{1eq26.o2uu}.	\\
	
	\noindent Also, 
	for $p=1$, equation \eqref{eqqq8} or \eqref{0eqqq78} yields the subsequent $q$-differential equation of  $\mathcal{A}_{\omega,q}(x)$, as shown in \cite{RazaMonomiality26}:

	\begin{equation*}
		\bigg(x{D}_{q,x}+\frac{\mathcal{A}_{q}^{'}(	{D}_{q,x})}{\mathcal{A}_{q}(	{D}_{q,x})}T_{q,x}{D}_{q,x}-[\omega]_{q}\bigg)\mathcal{A}_{\omega,q}(x)=0,
	\end{equation*}
	\text{or, alternatively} 
	\begin{equation*}
		\bigg(x\frac{\mathcal{A}_{q}(q{D}_{q,x})}{\mathcal{A}_{q}({D}_{q,x})}{D}_{q,x}+\frac{\mathcal{A}_{q}^{'}({D}_{q,x})}{\mathcal{A}_{(q)}({D}_{q,x})}{D}_{q,x}-[\omega]_{q}\bigg)\mathcal{A}_{\omega,q}(x)=0.
	\end{equation*}
	Furthermore, for 	 $p=1, q\to {1}^{-}$, equations \eqref{eqn:linie-0000i1} or \eqref{eqn:line-000010jj} and \eqref{1eq011130.2} yield the  multiplicative and derivative operators for Appell polynomials    $\mathcal{A}_{\omega}(x)$ \cite{dattoli2009monomiality}. Similarly, for 	 $p=1, q\to {1}^{-}$, equation \eqref{eqqq8} or \eqref{0eqqq78} yields the differential equation of  Appell polynomials $\mathcal{A}_{\omega}(x)$ \cite{dattoli2009monomiality}.
\end{remark}

%\noindent
%At the next section, we employ the $(p,q)$-quasi monomiality characteristics   to investigate  the $(p,q)$-quasi monomiality features for the 2-variable $(p,q)$-Hermite polynomials.
\section{$(p,q)$-Monomiality principle for 2-variable $(p,q)$-Hermite polynomials}
In this section, we use the concept of $(p,q)$-quasi monomials to investigate the $(p,q)$-quasi monomiality features for 2-variable $(p,q)$-Hermite polynomials $H_{\omega,p,q}(x,y)$. \\

\noindent For the sake of 2-variable $(p,q)$-Hermite polynomials $H_{\omega,p,q}(x,y)$, we provide its $(p,q)$-quasi-monomial.

\begin{theorem}\label{1existo2} 
	The subsequent  $(p,q)$-multiplicative and $(p,q)$-derivative operators treat the 2V$(p,q)$HP $H_{\omega,p,q}(x,y)$ as $(p,q)$-quasi-monomials: 
	\begin{equation}\label{1eq00130.2o}
		\hat{M}_{2V(p,q)HP}=xT_{p,x}T^2_{p,y}+ pyT^{-1}_{p,x}{D}_{p,q,x}T_{q,x}T^2_{p,y}~ 
		+qyT^{-1}_{p,x}{D}_{p,q,x}T_{q,x}T_{p,q,y},
	\end{equation}	
	or, alternatively
	
	\begin{equation}
		\hat{M}_{2V(p,q)HP}=xT_{p,x}T^2_{q,y}+ pyT^{-1}_{p,x}{D}_{p,q,x}T_{p,x}T^2_{p,y}~ 
		+qyT^{-1}_{p,x}{D}_{p,q,x}T_{p,x}T_{p,q,y}\label{eqn:lIIine-000010jj}  
	\end{equation}

	and
	\begin{equation}\label{1eq011130.200}
		\hat{P}_{{2V(p,q)}HP}=T^{-1}_{p,x}{D}_{p,q,x},
	\end{equation}
	respectively.    
\end{theorem}

%Taking the $q$-partial derivative of both sides of equation (\ref{1eq1.2}) with regard to $t$ using equation (\ref{3eq20.1oo}), we find
%\begin{equation}\label{1eq6.2}
%	\sum_{l=0}^{\infty}\hat{D}_{q,r}H^{(m)}_{l,q}(r,s) \frac{t^{l}}  {[l]_{q}{!}}=w e_{q} (rw) e_{q} (sw^m) .
%\end{equation}
%Again using
%equation \eqref{1eq1.2S} in the right hand side of equation (\ref{1eq6.2}), we have
%\begin{equation*}
%	\sum_{n=0}^{\infty}\hat{D}_{q,r}H^{(m)}_{l,q}(r,s) \frac{w^{l}}  {[l]_{q}{!}}=\sum_{l=1}^{\infty}H^{(m)}_{l-1,q}(r,s) \frac{w^{l}}  {[l-1]_{q}{!}} ,
%\end{equation*}
%which on comparing the equal powers of $w$ from both sides,   gives 
\begin{proof}
	Considering the (${p,q}$)-partial derivative of equation (\ref{1eq1.2}) regarding  to $t$, utilizing equation \eqref{3eq20.1}, we gain  
	\begin{equation*}
		\sum_{n=0}^{\infty}D_{p,q,t}H_{\omega,p,q}(x,y) \frac{t^{\omega}}{[\omega]_{p,q}{!}}
		=e_{p,q} \big(y(pt)^2\big) D_{p,q,t}e_{p,q} (xt)+e_{p,q} (qxt)  D_{p,q,t}e_{p,q} (yt^2).
	\end{equation*}
	%	\begin{equation*}
		%	\sum_{n=0}^{\infty}D_{p,q,t}H_{n,p,q}(x,y) \frac{t^{n}}{[n]_{p,q}~~{!}}
		%	=D_{p,q,t}e_{p,q} \big(yt^2\big) e_{p,q} (pxt)+ D_{p,q,t} e_{p,q}(xt)e_{p,q} \big (~ e_{p,q} (yq^2t^2)\big),
		%\end{equation*}
		Applying equations (\ref{3eq22.1}) and \eqref{1eq14.2} on the right part, we obtain
		\begin{multline}\label{34}
			\sum_{\omega=1}^{\infty}H_{\omega,p,q}(x,y) \frac{t^{\omega-1}}  {[\omega-1]_{p,q}{!}}
			=xe_{p,q} (pxt) e_{p,q} (p^2yt^2)+ pyt~ e_{p,q}(qxt)e_{p,q} (p^2yt^2)
			\\+qyt~e_{p,q} (qxt) e_{p,q} (pqyt^2).
		\end{multline}
		%\begin{equation}\label{34oo}
		%	\sum_{n=1}^{\infty}H_{n,p,q}(x,y) \frac{t^{n-1}}  {[n-1]_{p,q}~~{!}}
		%	=xe_{p,q} (pxt) e_{p,q} (q^2yt^2)+ pyt~ e_{p,q}(pxt)e_{p,q} (p^2yt^2)
		%	+qyt~e_{p,q}(pxt) e_{p,q} (pqyt^2).
		%\end{equation}
		Through the use of \eqref{1eq26.o2} to equation \eqref{34}, we obtain
		\begin{multline}\label{3499}
			\sum_{\omega=1}^{\infty}H_{\omega,p,q}(x,y) \frac{t^{\omega-1}}  {[\omega-1]_{p,q}{!}}
			=\Big(xT_{p,x}T^2_{p,y}+ pytT_{q,x}T^2_{p,y}~ 
			\\+qytT_{q,x}T_{p,q,y}\Big)e_{p,q}(xt) e_{p,q}(yt^2).
		\end{multline}
		\noindent
		\noindent
		Since  \cite{Razaon2021} ${D}_{p,q,x} e_{p,q} (xt) e_{p,q} (yt^2)=te_{p,q} (pxt) e_{p,q} (yt^2)$, then using equation \eqref{1eq26.o2}, we deduce 
		\begin{equation}\label{1eq9.2}
			T_{p,x}^{-1}	{D}_{p,q,x}e_{p,q} (xt) e_{p,q} (yt^2)=t e_{p,q} (xt) e_{p,q} (yt^2).
		\end{equation}
		Applying equations (\ref{1eq1.2}) and \eqref{1eq9.2} in the right portion of equation \eqref{3499}, allow us to obtain
		\begin{multline}\label{34i99}
			\sum_{\omega=1}^{\infty}H_{\omega,p,q}(x,y) \frac{t^{\omega-1}}  {[\omega-1]_{p,q}{!}}
			=\Big(xT_{p,x}T_{p^2,y}+ pyT^{-1}_{p,x}{D}_{p,q,x}T_{q,x}T_{p^2,y}~ 
			\\+qyT^{-1}_{p,x}{D}_{p,q,x}T_{q,x}T_{p,q,y}\Big)\sum_{\omega=0}^{\infty}H_{\omega,p,q}(x,y) \frac{t^{\omega}}{[\omega]_{p,q}{!}}.
		\end{multline}
		Comparing the identical powers of $t$ on each portion of the resulting equation, then using equation  \eqref{3eq1.5},  we obtain the statement (\ref{1eq00130.2o}) . \\
		%Comparing the equal powers of $t$ from  both sides of the resultant equation, then using equation \eqref{3eq1.5}, we get  assertion (\ref{1eq00130.2o}).\\ 
		
		\noindent
		Similarly, we obtain the assertion \eqref{eqn:lIIine-000010jj} by applying the $(p,q)$-partial derivative of each  part of the equation (\ref{1eq1.2}) with regard to $t$ by choosing $f(t)=e_{p,q}(yt^2)$ and $g(t)=e_{p,q}(xt)$ and employing identical lines of proof equation (\ref{1eq00130.2o}).\\

		\noindent
		Applying equation (\ref{1eq1.2}) in equation (\ref{1eq9.2}), then equating the identical powers of $t$ from each part
		of the resultant equation, we gain
		\begin{equation}\label{1eq7.2}
			T^{-1}_{p,x}{D}_{p,q,x}H_{\omega,p,q}(x,y)=[\omega]_{p,q} H_{\omega-1,p,q}(x,y), \qquad \omega\ge1.
		\end{equation}
		Considering equation \eqref{3eq2.5}, we  gain the statement \eqref{1eq011130.200}.
	\end{proof}
	\noindent
	We infer the following outcome from Theorem \ref{1existo2}:
	\begin{corollary}
		The subsequent ${(p,q)}$-differential equation is applicable for 2V$(p,q)$HP $H_{\omega,p,q}(x,y)$:
		\begin{multline}\label{eqqq99}
			\bigg(xT_{p,x}T^2_{p,y}T^{-1}_{p,x}{D}_{p,q,x}+ pyT^{-1}_{p,x}{D}_{p,q,x}T_{q,x}T^2_{p,y}T^{-1}_{p,x}{D}_{p,q,x}~ 
			\\+qyT^{-1}_{p,x}{D}_{p,q,x}T_{q,x}T_{p,q,y}T^{-1}_{p,x}{D}_{p,q,x}-[\omega]_{p,q}\bigg)H_{\omega,p,q}(x,y)=0,
		\end{multline}
		\text{or, alternatively}  
		\begin{multline}\label{0eqqq799}
			\bigg(xT_{p,x}T^2_{q,y}T^{-1}_{p,x}{D}_{p,q,x}+ pyT^{-1}_{p,x}{D}_{p,q,x}T_{p,x}T^2_{p,y}~T^{-1}_{p,x}{D}_{p,q,x} 
		\\	+qyT^{-1}_{p,x}{D}_{p,q,x}T_{p,x}T_{p,q,y}T^{-1}_{p,x}{D}_{p,q,x}-[\omega]_{p,q}\bigg)H_{\omega,p,q}(x,y)=0.
		\end{multline}
	\end{corollary}
	\begin{proof}
		The assertion \eqref{eqqq99} is derived from using the expressions \eqref{1eq00130.2o} and \eqref{1eq011130.200} of the $(p,q)$-multiplicative and $(p,q)$-derivative operators in the monomiality equation \eqref{3eq4.5}.\\
		
		\noindent
		Similarly, the assertion \eqref{0eqqq799} is obtained from using the expressions \eqref{eqn:lIIine-000010jj} and \eqref{1eq011130.200} of the $(p,q)$-multiplicative and $(p,q)$-derivative operators in the monomiality equation \eqref{3eq4.5}.
		
		%		using expressions \eqref{eqn:lIIine-000010jj} and  \eqref{1eq011130.20}  of the q-multiplicative and q-derivative operators, respectively,
		%		in monomiality equation \eqref{3eq4.5},, assertion \eqref{0eqqq799} is proved.	
	\end{proof}
	
	\begin{remark}
		For $p=1$, equations \eqref{1eq00130.2o} or \eqref{eqn:lIIine-000010jj} and \eqref{eqn:lIIine-000010jj} yield the respective $q$-multiplicative and $q$-derivative operators of 2-variable $q$-Hermite polynomials $H_{\omega,q}(x,y)$, as shown in \cite{RazaMonomiality26}:
		
		\begin{equation*}\label{1eq00130.2oiiuoo}
			\hat{M}_{2VqHP}=x+ y{D}_{q,x}T_{q,x}~ 
			+qy{D}_{q,x}T_{q,x}T_{q,y},
		\end{equation*}	
		or, alternatively 	\begin{equation*}
			\hat{M}_{2VqHP}=xT^2_{q,y}T^2_{q,y}+ y{D}_{q,x}~ 
			+qy{D}_{q,x}T_{q,y},
		\end{equation*} 
		\begin{equation*}
			\hat{P}_{2VqHP}={D}_{q,x},
		\end{equation*}
		where  $T_{q,x}$ are given at equation     \eqref{1eq26.o2uu}.	\\
		
		\noindent Also, 
		for $p=1$, equation \eqref{eqqq99} or \eqref{0eqqq799} yields the subsequent $q$-differential equation of  $H_{\omega,q}(x,y)$, as shown in \cite{RazaMonomiality26}:

		\begin{equation*}
			\bigg(x{D}_{q,x}+ y{D}_{q,x}^2T_{q,x}~ 
			+qy{D}_{q,x}T_{q,x}T_{q,y}{D}_{q,x}-[\omega]_{q}\bigg)H_{\omega,q}(x,y)=0,
		\end{equation*}
		\text{or, alternatively} 
		\begin{equation*}
			\bigg(xT^2_{q,y}{D}_{q,x}+ y{D}_{q,x}^2~ 
			+qy{D}_{q,x}T_{q,y}{D}_{q,x}-[\omega]_{q}\bigg)H_{\omega,q}(x,y)=0.
		\end{equation*}
		Furthermore, for 	 $p=1, q\to {1}^{-}$, equations \eqref{1eq00130.2o} or \eqref{eqn:lIIine-000010jj} and \eqref{eqn:lIIine-000010jj} yield the  multiplicative and derivative operators for     2-variable Hermite polynomials $H_{\omega}(x,y)$ \cite{dattoli1999hermite}. Similarly, for 	 $p=1, q\to {1}^{-}$, equation \eqref{eqqq99} or \eqref{0eqqq799} yields the differential equation of 2-variable Hermite polynomials  $H_{\omega}(x,y)$ \cite{dattoli1999hermite}.
	\end{remark}

	%\noindent
	%In this section, we introduce the $(p,q)$-Gould-Hopper polynomials ($(p,q)$GHP) $H^{(m)}_{n,p,q}(x,y)$ and obtain their series definition, recurrence relations and differential equation.\\

	\section{$(p,q)$-Monomiality for $(p,q)$-Gould-Hopper polynomials}
	\noindent
	In the next section, we  examine the   $(p,q)$-monomiality features  for the $(p,q)$-Gould-Hopper polynomials $H^{(m)}_{\omega,p,q}(x,y)$. \\
	
	\noindent
	The generating function and series characterization of the $(p,q)$-Gould Hopper polynomials ($(p,q)$GHP) $H^{(m)}_{\omega,p,q}(x,y)$ are recalled as \cite{Fadel26M}:
	\begin{equation}\label{1eq1.20}
		e_{p,q}(xt)e_{p,q}(yt^m)=\sum_{\omega=0}^{\infty}	H^{(m)}_{\omega,p,q}(x,y)\frac{t^\omega}{[\omega]_{p,q}!},
	\end{equation}
		\begin{equation*}\label{1eq3.2}
		H^{(m)}_{\omega,p.q}(x,y)=[\omega]_{p,q}!\sum_{k=0}^{\lbrack {\omega/}{m}\rbrack}\frac{p^{\left( _{2}^{k }\right)}y^kp^{\binom{\omega-mk}{2}}x^{\omega-mk}}{[k]_{p,q}![\omega-mk]_{p,q}!},  \qquad\qquad 0\leq k\leq\frac{\omega}{m}.
	\end{equation*}

	\noindent	
	The subsequent lemma must be demonstrated to determine the $(p,q)$-multiplicative operator of the $(p,q)$GHP $H^{(m)}_{n,p.q}(x,y)$:
	\begin{lemma}\label{ll} For  $(p,q)$-exponential function $e_{p,q} (yt^m )$,   the  subsequent $(p,q)$-derivative formula holds true:
		\begin{equation}\label{10eq00130.200g0}
			{D}_{p,q,t}~e_{p,q} (yt^m )=yt^{m-1}T_{(p,q,y;m)}e_{p,q}\big(yt^m\big),
		\end{equation}
		where 
		
		\begin{equation}\label{toos}
			T_{(p,q,y;m)}:=	p^{m-1}T^{m}_{p,y}+p^{m-2}qT^{m-1}_{p,y}T_{q,y} +\dots+q^{m-1}T_{q,y}^{m-1}T_{p,y}
		\end{equation}
		and $T_{(p,q,y;m)}\to m ~~\text{as}~~ p=1, q\to1^{-}.$
	\end{lemma}
	\begin{proof}
		Through view of formulas \eqref{3eq9.1} and \eqref{3eq21.1}, we  gain
		\begin{equation}\label{01eq103.2}
			{D}_{p,q,t} ~e_{p,q} (yt^m)
			=\sum_{\omega=0}^{\infty}\frac{p^{\left( _{2}^{\omega }\right)}y^\omega {[m\omega]_{p,q}} t^{m\omega-1}}{[\omega]_{p,q}!}.
		\end{equation}
		From equation (\ref{3eq1.1}), we obtain
		\begin{align}\label{01eq13.2}
			\frac{[m\omega]_{p,q}}{[\omega]_{p,q}}=p^{m\omega-\omega}+p^{m\omega-2\omega}q^\omega+\dots+p^{2\omega}q^{m\omega-3\omega}+p^\omega q^{m\omega-2\omega}+q^{m\omega-\omega}.
		\end{align}
		
		%	\begin{align}\label{01eq13.2o}
			%		\frac{[mn]_{p,q}}{[n]_{p,q}}=q^{mn-n}+q^{mn-2n}+\dots+q^{2n}+q^n+1.
			%	\end{align}
		\noindent By employing equation \eqref{01eq13.2} on the right part  of equation \eqref{01eq103.2}, we obtain
		{
			\thinmuskip=1mu
			\medmuskip=0.5mu
			\thickmuskip=1mu
			\addtolength{\arraycolsep}{-4pt}
		\begin{multline*}
			{D}_{p,q,t}~e_{p,q} (yt^m )=\sum_{\omega=1}^{\infty}\frac{p^{\left( _{2}^{\omega }\right)}y^\omega(p^{m\omega-\omega}+p^{m\omega-2\omega}q^\omega}{[\omega-1]_{p,q}!}\\\frac{+\dots+p^{2\omega}q^{m\omega-3\omega}+p^\omega q^{m\omega-2\omega}+q^{m\omega-\omega}) t^{m\omega-1}}{[\omega-1]_{p,q}!},
		\end{multline*}
	}
		which on simplification, becomes
		%	\begin{equation*}
			%		\hat{D}_{q,t} ~e_{q} (yt^m )
			%		=\sum_{n=1}^{\infty}\frac{y^nq^{mn-n} t^{mn-1}}{[n-1]_{q}!}+\sum_{n=1}^{\infty}\frac{y^n q^{mn-2n}t^{mn-1}}{[n-1]_{q}!}+\dots+\sum_{n=1}^{\infty}\frac{y^n t^{mn-1}}{[n-1]_{q}!},
			%	\end{equation*}
		%	or, equivalently
		{
			\thinmuskip=1mu
			\medmuskip=0mu
			\thickmuskip=1mu
			\addtolength{\arraycolsep}{-4pt}
		\begin{multline*}
			{D}_{p,q,t} ~e_{p,q} (yt^m )=\sum_{\omega=0}^{\infty}\frac{p^{\binom{\omega+1}{2}}yp^{m-1}t^{m-1}(yp^{m-1})^{\omega} t^{\omega m}}{[\omega]_{p,q}!}\\+\sum_{\omega=0}^{\infty}\frac{p^{\binom{\omega+1}{2}}yp^{m-2}qt^{m-1}(yp^{m-2}q)^{\omega} t^{m\omega}}{[\omega]_{p,q}!}\\+\dots+\sum_{\omega=0}^{\infty}\frac{p^{\binom{\omega+1}{2}}yq^{m-1}t^{m-1}(yq^{m-1})^{\omega} t^{\omega m}}{[\omega]_{p,q}!},
		\end{multline*}
	}
		as $\binom{\omega}{2}+\omega=\binom{\omega+1}{2}$, we have
		\begin{multline*}
			{D}_{p,q,t} ~e_{p,q} (yt^m )=\sum_{\omega=0}^{\infty}\frac{p^{\binom{\omega}{2}}yp^{m-1}t^{m-1}(yp^{m})^{\omega} t^{\omega m}}{[\omega]_{p,q}!}\\+\sum_{\omega=0}^{\infty}\frac{p^{\binom{\omega}{2}}yp^{m-2}qt^{m-1}(yp^{m-1}q)^{\omega} t^{m\omega}}{[\omega]_{p,q}!}\\+\dots+\sum_{\omega=0}^{\infty}\frac{p^{\binom{\omega}{2}}yq^{m-1}t^{m-1}(ypq^{m-1})^{\omega} t^{\omega m}}{[\omega]_{p,q}!}.
		\end{multline*}
		Applying equation (\ref{3eq9.1}) to the right part of the previous equation, yields
		\begin{multline}\label{1eq13.2}
			{D}_{p,q,t}~e_{p,q} (yt^m )=yt^{m-1}\Big\{p^{m-1}e_{p,q}(yp^{m}t^m)+p^{m-2}qe_{p,q}(yp^{m-1}qt^m)\\+\dots+q^{m-1}e_{p,q}(ypq^{m-1}t^m)\Big\}.
		\end{multline}
		%or, equivalently
		%\begin{equation}\label{1eq00130.2000}
		%	\hat{D}_{q,t}~e_{q} (yt^m )=y(qt)^{m-1}\bigg\{e_q\Big(\frac{y}{q}(qt)^m\Big)+q^{-1}e_q\Big(q^{-2}(qt)^m\Big) +\dots+q^{-(m-1)}e_q\Big(q^{-m}y(qt)^m\Big)\bigg\}.
		%\end{equation}
		Further, we use the $(p,q)$-dilatation relation \eqref{1eq26.2} in
		equation \eqref{1eq13.2}, so that, we have 
		\begin{multline*}
			{D}_{p,q,t}~e_{q} (yt^m )=yt^{m-1}\bigg\{p^{m-1}T^{m}_{p,y}+p^{m-2}qT^{m-1}_{p,y}T_{q,y} \\+\dots+q^{m-1}T_{q,y}^{m-1}T_{p,y}\bigg\}e_{p,q}(yt^m),
		\end{multline*}
		%	that is
		%	\begin{equation}\label{1eq00130.200}
			%		\hat{D}_{p,q,t}~e_{p,q} (xt^m )=xt^{m-1}\bigg\{1+qT_{x,q} +\dots+q^{m-1}\bigg\}e_{p,q}\big(xt^m\big),
			%	\end{equation}
		or, alternatively
		\begin{equation*}
			{D}_{p,q,t}~e_{p,q} (yt^m )=yt^{m-1}T_{(p,q,y;m)}e_{p,q}\big(yt^m\big),
		\end{equation*}
		where $T_{(p,q,y;m)}$ is given by equation \eqref{toos}.
		%\begin{equation}\label{10eq00130.200}
		%	\hat{D}_{q,t}~e_{q} (yt^m )=yt^{m-1}q^{m-1}\bigg(\frac{1-q^{-m}T^{-m}_{y}}{1-q^{-1}T^{-1}_{y}}\bigg)T^{-1}_{y}e_q\big(y(qt)^m\big)=yt^{m-1}q^{m-1}T_{(y;m)}T^{m-1}_{y}e_q(yt^m).
		%\end{equation}
		%From equation \eqref{10eq00130.200}, we have
		%\begin{align}\label{8005}
		%	q^{m-1}T_{(y;m)}T^{m-1}_{y}&	=q^{m-1}\Big(\frac{1-q^{-m}T^{-m}_{y}}{1-q^{-1}T^{-1}_{y}}\Big)T^{m-1}_{y}\notag\\&=q^{m-1}\Big(1+q^{-1}T^{-1}_{y}+q^{-2}T^{-2}_{y}+\dots+q^{-(m-1)}T^{-(m-1)}_{y}\Big)T^{m-1}_{y},
		%\end{align}
		%	which on simplification becomes
		%\begin{equation*}
		%	q^{m-1}T_{(y;m)}T^{m-1}_{y}	=(q^{m-1}T^{m-1}_{y}+q^{m-2}T^{m-2}_{y}+\dots+qT_{y}+1)=\Big(\frac{1-q^{m}T^{m}_{y}}{1-qT_{y}}\Big),
		%\end{equation*}
		%so, we have
		%\begin{align}\label{805}
		%	q^{m-1}T_{(y;m)}T^{m-1}_{y}=T_{(y;-m)}.
		%\end{align}		
		%Using equation \eqref{805} in equation \eqref{10eq00130.200}, assertion \eqref{10eq00130.200g0}, follows.
		%%
		%%	where 
		%%
		%%	\begin{align}
			%%		\lim_{q\to1^{-}}T_{(y;-m)}&=\lim_{q\to1^{-}}	\frac{1-q^{m}T^{m}_{y}}{1-qT_{y}}\notag\\&=\lim_{q\to1^{-}}\bigg\{1+qT_{y}+\dots+q^{m-1}T^{m-1}_{y}\bigg\}\notag\\&=(1+1+\dots+1)\notag\\&=m.
			%%	\end{align}
	\end{proof}
	\begin{remark}\label{41}
		Since	for $p=1$, we have ${D}_{p,q,t}$ $\to$ ${D}_{q,t}$ and $e_{p,q}(yt^m)$ $\to$ $e_q{(yt^m)}$, therefore for $p=1$, the well-known result of  $q$-calculus \cite{RazaMonomiality26}:
		\begin{equation*}
			{D}_{q,t}~e_{q} (yt^m )=yt^{m-1}T_{(q,y;m)}e_{q}\big(yt^m\big),
		\end{equation*}
		where
		\begin{equation}\label{hh}
			T_{(q,y;m)}:=	\frac{1-q^{m}T^{m}_{q,y}}{1-qT_{q,y}}=1+qT_{q,y}+\dots+q^{m-1}T^{m-1}_{q,y}.
		\end{equation}
		\noindent Also,  for $p=1, q\to1^{-}$, we have ${D}_{p,q,t}$ $\to$ ${D}_{t}$ and $e_{p,q}(yt^m)$ $\to$ $exp{(yt^m)}$, therefore for $q\to1^{-}$ , the well-known result of ordinary calculus follows from the Lemma \ref{ll}:
		\begin{equation*}
			{D}_t~exp({yt^m})=myt^{m-1}~exp{(yt^m)}.
		\end{equation*}
		%	where ${D}_t$ denotes the ordinary derivative with respect to $t$.\\
		
		%	\noindent
		
	\end{remark}
	\noindent
	To put the $(p,q)$-Gould-Hopper polynomials into the $(p,q)$-monomiality formalism, we prove the following result:
	\begin{theorem}\label{s3exist}
		The subsequent $(p,q)$-multiplicative and $(p,q)$-derivative operators treat the  $(p,q)$-Gould-Hopper polynomials $H_{\omega,p,q}^{(m)}(x,y)$   as $(p,q)$-quasi-monomials:
		\begin{equation}\label{1eq00130.2oi}
			\hat{M}_{(p,q)GH}=xT_{p,x}T^m_{q,y}+yT^{1-m}_{p,x}{D}^{m-1}_{p,q,x}T_{p,x}T_{(p,q,y;m)},
		\end{equation}	
		or, alternatively 	\begin{equation}\label{01eq00130.2oo}
			\hat{M}_{(p,q)GH}=xT_{p,x}T^m_{p,y}+yT^{1-m}_{p,x}{D}^{m-1}_{p,q,x}T_{q,x}T_{(p,q,y;m)},
		\end{equation} 
		\begin{equation}\label{1eq0ii0130.20}
			\hat{P}_{(p,q)GH}=T^{-1}_{p,x}{D}_{p,q,x},
		\end{equation}
		respectively.
	\end{theorem}
	\begin{proof}
		\noindent
		Considering the (${p,q}$)-partial derivative of equation (\ref{1eq1.20}) regarding  to $t$, utilizing equation \eqref{3eq20.1}, we have  
		
		%	Taking the $(p,q)$-partial derivative of both sides of  equation \eqref{1eq1.20}  with  regard to $t$  by using equation \eqref{3eq20.1}, it follows that
		\begin{multline}\label{1eq100.2}
			\sum_{\omega=1}^{\infty} \frac{t^{\omega-1}}  {[\omega-1]_{p,q}{!}}H_{\omega,p,q}^{(m)}(x,y)=e_{p,q} (y(qt)^m){D}_{p,q,t}e_{p,q} (xt)\\+e_{p,q} (pxt)~ {D}_{p,q,t}e_{p,q} (yt^m),
		\end{multline}
		which on using  equation \eqref{10eq00130.200g0}  to the right part of the previous equation, becomes
		\begin{multline}\label{01eq0100.2}
			\sum_{\omega=1}^{\infty} \frac{t^{\omega-1}}  {[\omega-1]_{p,q}{!}}H^{(m)}_{\omega,p,q}(x,y)=xe_{p,q} (pxt)e_{p,q}(y(qt)^m)\\+yt^{m-1}T_{(p,q,y;m)}e_{p,q} (pxt)e_{p,q}\big(yt^m\big),
		\end{multline}
		where $T_{(p,q,y;m)}$ is given by equation \eqref{toos}.\\
		
		\noindent
		Applying ${D}_{p,q,x}$ on $e_{p,q} (xt) e_{p,q} (yt^m)$  by using equation (\ref{3eq22.1}), we deduce

		\begin{equation}\label{1eq9.oo2}
			{D}_{p,q,x}e_{p,q} (xt) e_{p,q} (yt^m)=t e_{p,q} (pxt) e_{p,q} (yt^m).
		\end{equation}
		
		\noindent
		In view of equations  \eqref{1eq26.o2} and \eqref{1eq9.oo2}, equation \eqref{01eq0100.2} becomes 
		\begin{multline}\label{1eq0100.2S}
			\sum_{\omega=0}^{\infty} \frac{t^{\omega}}  {[\omega]_{p,q}{!}}H^{(m)}_{\omega+1,p,q}(x,y)=\bigg(xT_{p,x}T^m_{q,y}\\+yT^{1-m}_{p,x}{D}^{m-1}_{p,q,x}T_{p,x}T_{(p,q,y;m)}\bigg)e_{p,q}(xt)e_{p,q}(yt^m).
		\end{multline}
		Utilizing equation (\ref{1eq1.20}) on the right aspect of equation \eqref{1eq0100.2S} and comparing the  identical powers of $t$ on each part of the resultant equation, we obtain
		\begin{equation}\label{1eq2100.2S}
			\bigg(xT_{p,x}T^m_{q,y}+yT^{1-m}_{p,x}{D}^{m-1}_{p,q,x}T_{p,x}T_{(p,q,y;m)}\bigg)H^{(m)}_{\omega,p,q}(x,y)=H^{(m)}_{\omega+1,q}(x,y),
		\end{equation}
		which on the light of the monomiality equation \eqref{3eq1.5}, leads to the assertion \eqref{1eq00130.2oi}.\\
		
		\noindent
		Similarly, we obtain assertion \eqref{01eq00130.2oo} through differentiating each part of equation (\ref{1eq1.20}) with regard to $t$ through considering $f(t)=e_{p,q}(xt)$ and $g(t)=e_{p,q}(yt^m)$, then we repeat our steps for the justification of claim \eqref{1eq00130.2oi}.\\

		\noindent
		Using equation (\ref{1eq1.20}) on each part of equation \eqref{1eq9.oo2}, we have 
		\begin{align*}
			\sum_{\omega=0}^{\infty}{D}_{p,q,x}H_{\omega,p,q}^{(m)}(x,y) \frac{t^{\omega}}  {[\omega]_{q}{!}}=\sum_{\omega=0}^{\infty}H_{\omega,p,q}^{(m)}(px,y)\frac{t^{\omega+1}}  {[\omega]_{p,q}{!}}.
		\end{align*}		
		\noindent
		Utilizing equation \eqref{1eq26.o2} in the right  portion of the aforementioned equation, then comparing the   identical powers of $t$ on the resultant equation, we  have
		\begin{equation}
			T^{-1}_{p,x}{D}_{p,q,x}H_{\omega,q}^{(m)}(x,y)=[\omega]_{p,q}H_{\omega-1,p,q}^{(m)}(x,y), \qquad \omega\ge1,
		\end{equation}
		which yields equation \eqref{1eq0ii0130.20}.
	\end{proof}
	
	\noindent
	We infer the following outcome from Theorem \ref{s3exist}:
	\begin{corollary}
		The subsequent ${(p,q)}$-differential equation is applicable for $(p,q)$GHP $H^{(m)}_{\omega,p,q}(x,y)$:
		\begin{multline}\label{eqqq9iioo9o0}
			\bigg(xT_{p,x}T^m_{q,y}T^{-1}_{p,x}{D}_{p,q,x}+yT^{1-m}_{p,x}{D}^{m-1}_{p,q,x}T_{p,x}T_{(p,q,y;m)}T^{-1}_{p,x}{D}_{p,q,x}\\-[\omega]_{p,q}\bigg)H^{(m)}_{\omega,p,q}(x,y)=0,
		\end{multline}
		\text{or, alternatively} 
		\begin{multline}\label{0eqqq799ook0}
			\bigg(xT_{p,x}T^m_{p,y}T^{-1}_{p,x}{D}_{p,q,x}+yT^{1-m}_{p,x}{D}^{m-1}_{p,q,x}T_{q,x}T_{(p,q,y;m)}T^{-1}_{p,x}{D}_{p,q,x}\\-[\omega]_{p,q}\bigg)H^{(m)}_{\omega,p,q}(x,y)=0.
		\end{multline}
	\end{corollary}
	\begin{proof}
		The assertion \eqref{eqqq9iioo9o0} is derived from using the expressions \eqref{1eq00130.2oi}
		and \eqref{1eq0ii0130.20} of the $(p,q)$-multiplicative and $(p,q)$-derivative operators in the monomiality equation \eqref{3eq4.5}.\\

		\noindent
		Similarly, the assertion \eqref{0eqqq799ook0} is obtained from using the expressions   \eqref{01eq00130.2oo}
		and \eqref{1eq0ii0130.20} of the $(p,q)$-multiplicative and $(p,q)$-derivative operators in the monomiality equation \eqref{3eq4.5}.
		
		%		using expressions \eqref{eqn:lIIine-000010jj} and  \eqref{1eq011130.20}  of the q-multiplicative and q-derivative operators, respectively,
		%		in monomiality equation \eqref{3eq4.5},, assertion \eqref{0eqqq799} is proved.	
	\end{proof}
	\begin{remark}
		For $p=1$, equations \eqref{1eq00130.2oi} or \eqref{01eq00130.2oo} and \eqref{1eq0ii0130.20} yield the respective $q$-multiplicative and $q$-derivative operators of $q$-Gould-Hopper  polynomials $H^{(m)}_{\omega,q}(x,y)$, as shown in \cite{RazaMonomiality26}:
		
		\begin{equation*}
			\hat{M}_{qGH}=xT^m_{q,y}+y{D}^{m-1}_{q,x}T_{(q,y;m)},
		\end{equation*}	
		or, alternatively 	\begin{equation*}
			\hat{M}_{qGH}=x+y{D}^{m-1}_{q,x}T_{q,x}T_{(q,y;m)},
		\end{equation*} 
		\begin{equation*}\label{1eq0ii0130.2pp0}
			\hat{P}_{qGH}={D}_{q,x},
		\end{equation*}
		where $T_{(q,y;m)}$ and $T^m_{q,x}$ are given at equations \eqref{hh} and    \eqref{1eq26.o2uu}, respectively.	\\
		
		\noindent Also, 
		for $p=1$, equations \eqref{eqqq9iioo9o0} or \eqref{0eqqq799ook0} yield the subsequent $q$-differential equation of  $H^{(m)}_{\omega,q}(x,y)$, as shown in \cite{RazaMonomiality26}:

		\begin{equation*}
			\bigg(xT^m_{q,y}{D}_{q,x}+y{D}^{m-1}_{q,x}T_{(q,y;m)}{D}_{q,x}-[\omega]_{q}\bigg)H^{(m)}_{\omega,q}(x,y)=0,
		\end{equation*}
		\text{or, alternatively} 
		\begin{equation*}
			\bigg(x{D}_{q,x}+y{D}^{m-1}_{q,x}T_{q,x}T_{(q,y;m)}{D}_{q,x}-[\omega]_{q}\bigg)H^{(m)}_{\omega,q}(x,y)=0.
		\end{equation*}
		Furthermore, for 	 $p=1, q\to {1}^{-}$, equations \eqref{1eq00130.2oi} or \eqref{01eq00130.2oo} and \eqref{1eq0ii0130.20} yield the  multiplicative and derivative operators for  Gould-Hopper  polynomials  $H^{(m)}_{\omega}(x,y)$ \cite{MR1765943}. Similarly, for 	 $p=1, q\to {1}^{-}$, equation
		\eqref{eqqq9iioo9o0} or \eqref{0eqqq799ook0} yield the differential equation of Gould-Hopper  polynomials $H^{(m)}_{\omega}(x,y)$ \cite{MR1765943}.
	\end{remark}
	
	\section{Conclusions}
	The primary implications outlined in Sections 2, 3, and 4 focus on defining the concept of the $(p,q)$-monomiality principle for $(p,q)$-polynomials and examining the formalism that goes along with it. Moreover, we  have shown how the $(p,q)$-monomiality principle is applied to explore the $(p,q)$-monomiality properties for the $(p,q)$-Appell polynomials, $(p,q)$-Gould-Hopper polynomials, and 2-variable $(p,q)$-Hermite polynomials and presented the formalism that is associated along with it. 	
	In the theory of the $(p,q)$-special polynomials, our treatment of the $(p,q)$-monomiality principle might be seen as the start of a new idea. The $(p,q)$-quasi-monomiality of a number of novel and established families of $(p,q)$-special polynomials can be discovered using this concept. We can place $(p,q)$-special polynomials in the context of particular solutions of generalized forms of $(p,q)$-partial differential equations and $(p,q)$-integro-differential equations based on how $(p,q)$-monomiality is handled. Among these, $(p,q)$-operational procedures are essential because they are more similar to the standard mathematical tools and implementations of solving $(p,q)$-differential equations.
	Exploitation of the related concept of $(p,q)$-monomiality principle for $(p,q)$-special functions to examine certain other properties is an open research task.

\end{document}